%% file: main.tex
\documentclass[11pt]{amsart}

\input{macros}

\title{Topoi, abelian group objects and Tannaka--Krein duality}
\author{Julio Sampietro Christ}
\address{Instituto de Matem\'aticas, Unidad Cuernavaca, UNAM, M\'exico}
\email{julio.sampietro@im.unam.mx}

\begin{document}

\begin{abstract}
  In this paper we seek to tackle two problems, in the vein of the
  Tannaka--Krein duality theorem. First, when does the category of abelian
  group objects of a topos determine the topos (the ``Tannaka'' part)? And
  second, when is a given abelian category of the form $\Ab(\E)$ for some topos
  $\E$ (the ``Krein recognition'' part)? All our results rely on the tensor
  product and a notion of points, which we think of as fiber functors: given a
  topos with enough points, the induced fiber functors on $\Ab(\E)$, together
  with its tensor product, completely determine $\E$, and we give precise
  conditions under which an abelian category with a tensor product and fiber
  functors is of the form $\Ab(\E)$ for some topos $\E$.
\end{abstract}

\maketitle

\input{sections/01-introduction}
\input{sections/02-preliminaries}
\input{sections/03-tensor-category}
\input{sections/04-coalgebras}
\input{sections/05-points}
\input{sections/06-krein}
\input{sections/07-example}

\input{sections/99-acknowledgments}

\bibliographystyle{amsalpha}
\bibliography{references}

\end{document}

%% file: macros.tex
\usepackage[utf8]{inputenc}
\usepackage[T1]{fontenc}
\usepackage{amsmath,amssymb,amsthm,mathtools}
\usepackage{mathrsfs}
\usepackage{enumitem}
\usepackage{tikz-cd}
\usepackage{xcolor}
\usepackage[colorlinks=true,linkcolor=blue,citecolor=blue]{hyperref}

\theoremstyle{plain}
\newtheorem{theorem}{Theorem}[section]
\newtheorem{proposition}[theorem]{Proposition}
\newtheorem{lemma}[theorem]{Lemma}
\newtheorem{corollary}[theorem]{Corollary}
\newtheorem*{claim}{Claim}
\newtheorem*{thmintro}{Theorem}
\newtheorem*{theoremA}{Theorem A}
\newtheorem*{theoremB}{Theorem B}
\theoremstyle{definition}

\theoremstyle{remark}
\newtheorem{remark}[theorem]{Remark}
\newtheorem*{question}{Question}

\newcommand{\E}{\mathcal{E}}          
\newcommand{\D}{\mathcal{D}}          
\newcommand{\cat}[1]{\mathcal{#1}}    
\newcommand{\J}{\mathcal{J}}          
\newcommand{\A}{\mathcal{A}}          
\newcommand{\Set}{\mathbf{Set}}
\newcommand{\Ab}{\mathbf{Ab}}
\newcommand{\Topoi}{\mathbf{Topoi}}
\newcommand{\AbCat}{\mathbf{AbCat}}
\newcommand{\Mod}[1]{#1\text{-}\mathbf{Mod}}
\DeclareMathOperator{\Sh}{Sh}
\DeclareMathOperator*{\colim}{colim}
\DeclareMathOperator{\coker}{coker}
\DeclareMathOperator{\Gr}{Gr}
\DeclareMathOperator{\Free}{Free}
\DeclareMathOperator{\coalg}{co\text{-}alg}
\newcommand{\op}{\mathrm{op}}
\newcommand{\id}{\mathrm{Id}}
\newcommand{\one}{\mathbf{1}}         
\newcommand{\unit}{I}                 

\newcommand{\Z}{\mathbb{Z}}
\newcommand{\free}[1]{\Z[#1]}                 
\newcommand{\pfree}[1]{\widetilde{\Z}[#1]}    
\newcommand{\sh}[1]{{#1}^{\#}}                 
\newcommand{\tensor}{\otimes_{\Z}}
\newcommand{\ptensor}{\mathbin{\widetilde{\otimes}_{\Z}}}

\newcommand{\C}{\mathbb{C}}
\newcommand{\BG}{\mathbb{B}G}
\newcommand{\Rep}{\mathrm{Rep}}
\newcommand{\Vect}{\mathrm{Vect}}
\newcommand{\G}{\mathbb{G}}                   
\newcommand{\can}{\mathrm{can}}

%% file: sections/01-introduction.tex
\section{Introduction}
\label{sec:introduction}

The first aim of this paper is to understand the following:
\begin{quote}
  Given a Grothendieck topos $\E$, to what extent does the category of abelian
  group objects, $\Ab(\E)$, determine $\E$?
\end{quote}
Knowing $\Ab(\E)$ as \emph{an abelian category} is not enough to recover
$\E$. For this we invoke:

\begin{thmintro}[\cite{Hertweck}]
  There exist two finite groups $G$, $H$ such that $G \not\cong H$ but
  $\Z[G] \cong \Z[H]$.
\end{thmintro}

In particular, if $\E = G\text{-}\Set$ and $\D = H\text{-}\Set$ are the topoi
of $G$-sets and $H$-sets, then
\[
  \Ab(\E) \simeq \Mod{\Z[G]} \simeq \Mod{\Z[H]} \simeq \Ab(\D).
\]
However, $\E \not\simeq \D$. To recover $\E$, one needs to remember more of
$\Ab(\E)$.

Our approach is based on Tannaka(--Krein) duality \cite{Tannaka, Krein}.
Recall:

\begin{thmintro}[\cite{DeligneMilne}]
  If $G$ is an affine algebraic group over a field $k$, then $G$ can be
  recovered from its category of finite-dimensional representations
  $\Rep_k(G)$, \emph{with the additional data}:
  \begin{enumerate}[label=(\roman*)]
    \item the tensor product structure;
    \item the forgetful functor $\Rep_k(G) \to \Vect_k$.
  \end{enumerate}
\end{thmintro}

For any Grothendieck topos $\E$, the category $\Ab(\E)$ has a natural tensor
product structure. Furthermore, if $\E = G\text{-}\Set$, then the forgetful map
$\Ab(\E) \to \Ab$ corresponds to a point (namely, evaluating at $\mathrm{pt}$).
This functor is conservative. However, even if $\E$ has enough points, one
cannot hope for a single conservative functor. At best, one has a jointly
conservative family of points $\{p_i\}_{i \in I}$, which induce
\[
  \bigl\{p_i^*|_{\Ab(\E)} \colon \Ab(\E) \to \Ab\bigr\}_{i \in I}.
\]
With this in mind, we state:

\begin{theoremA}
  If $\E$ has enough points, then $\Ab(\E)$ with:
  \begin{enumerate}[label=(\roman*)]
    \item its tensor product,
    \item a jointly conservative family
      $\{p_i^*|_{\Ab(\E)} \colon \Ab(\E) \to \Ab\}_{i \in I}$,
  \end{enumerate}
  completely determines $\E$ up to canonical equivalence.
\end{theoremA}

We remark that we \emph{only} make use of the restriction of the family of
points to $\Ab(\E)$, which we think of as fiber functors.

The proof of the theorem starts by looking at coalgebra objects in $\Ab(\E)$.
This should not be surprising: $\Z[G] \cong \Z[H]$ as Hopf algebras if and
only if $G \cong H$.

The techniques of the proof allow us to describe the ``functor''
\begin{align*}
  \Ab \colon \bigl(\Topoi^{\mathrm{pts}}\bigr)^{\op} &\longrightarrow (\AbCat, \otimes) \\
  \E &\longmapsto (\Ab(\E), \otimes),
\end{align*}
where $\Topoi^{\mathrm{pts}}$ is the ``category'' of topoi with enough points
and $(\AbCat,\allowbreak \otimes)$ is the ``category'' of abelian categories with a tensor
product. Namely (Corollary~\ref{cor:Ab-functor}), we determine that it is
faithful up to isomorphism, and we determine its essential image on morphisms.
More precisely (Theorem~\ref{thm:fiber-functors}):

\begin{theoremB}
  Let $\D$, $\E$ be topoi with enough points, and let
  $F \colon \Ab(\E) \to \Ab(\D)$ be an exact, cocontinuous, additive tensor
  functor which maps free coalgebras to free coalgebras (in the sense of
  Section~\ref{sec:points}). Then there exists a unique geometric morphism
  $(f_*, f^*) \colon \D \to \E$ such that $f^*|_{\Ab(\E)} \cong F$.
\end{theoremB}

The second aim of the paper is the ``Krein recognition theorem'' (classically,
it detects which categories are of the form $\Rep_k(G)$ for some $G$), which
determines the essential image on objects of $\Ab$. In other words, we ask
ourselves:
\begin{quote}
  When is $(\A, \otimes) \in (\AbCat, \otimes)$ equivalent to $\Ab(\E)$ for
  some $\E$?
\end{quote}

We give the following conditions on $(\A, \otimes, \unit)$:
\begin{enumerate}[label=(\arabic*)]
  \item there exists a jointly conservative family
    $\{p_i^* \colon \A \to \Ab\}_{i \in I}$ of additive tensor functors that are
    exact and preserve small colimits;
  \item $\otimes$ commutes with colimits;
  \item $\A$ has small colimits.
\end{enumerate}
These conditions do not guarantee that $\E = \Free(\A)$, the category of
``free'' coalgebra objects in $\A$ (see Section~\ref{sec:krein}), is a
Grothendieck topos, but only because we lack a generating set. If we ask such a
condition on $\A$:
\begin{enumerate}[label=(G), leftmargin=*]
  \item there exists a small family $\{G_k\}_{k \in K}$ of free coalgebras such
    that, for every free coalgebra $A$, the coalgebra maps $G_k \to A$ are
    jointly epimorphic in $\A$,
\end{enumerate}
then one has (Theorem~\ref{thm:Free-topos}) that $\E = \Free(\A)$ is a
Grothendieck topos, and that the $p_i^*$ induce a jointly conservative family
of points of $\E$.

Furthermore, if in addition the ``free objects'' in $\A$ generate $\A$ in the
following sense:
\begin{enumerate}[label=(G$'$), leftmargin=*]
  \item for every $A \in \A$, there exists an epimorphism
    $\bigoplus \iota(G_k) \to A$, where $\iota \colon \Free(\A) \to \A$ is the
    inclusion,
\end{enumerate}
then one can guarantee that $(\A, \otimes, \unit)$ is actually the abelian
category of abelian group objects in a topos: $\A \simeq \Ab(\E)$ as tensor
categories (Theorem~\ref{thm:krein}).

We conclude by studying the case where we have a single fiber functor
(Section~\ref{sec:example}). This ties in with the work of
Rogers~\cite{RogersDiscrete, RogersTopological}, and we derive conditions under
which any such abelian category is of the form $\Mod{\Z[M]}$ for some monoid
$M$.

\begin{remark}\label{rem:other-rings}
  While everything in this paper concerns abelian group objects and tensor
  products over $\Z$, the only property of $\Z$ that we use seems to be that it
  has no nontrivial idempotents (see Remark~\ref{rem:idempotents}). Hence the
  results of this paper should also hold if one replaces $\Ab$ by $\Mod{R}$,
  $\Ab(\E)$ by the category $\Mod{R}(\E)$ of modules over the constant sheaf
  $R$, and $\Z$ by $R$, where $R$ is a nonzero commutative ring with no
  nontrivial idempotents; for example, $\Vect_k(\E)$ for a field $k$.
\end{remark}

%% file: sections/02-preliminaries.tex
\section{Conventions}
\label{sec:conventions}

Every topos in this paper is a Grothendieck topos, and by this we mean a
category $\E$ equivalent to $\Sh(\cat{C}, \J)$, where $\cat{C}$ is a small
category and $\J$ is a Grothendieck topology on it.

A geometric morphism $f \colon \E \to \D$ between topoi is a pair
$(f_*, f^*)$ of adjoint functors $f^* \dashv f_*$, with
$f_* \colon \E \to \D$, such that $f^*$ preserves finite limits. A point of
$\E$ is a geometric morphism $p \colon \Set \to \E$ (note that
$\Set = \Sh(\mathrm{pt})$ is a topos). A family of points $\{p_i\}$ is
\emph{jointly conservative} if the inverse images $p_i^*$ are jointly
conservative. A topos \emph{has enough points} if it has a jointly conservative
set of points.

%% file: sections/03-tensor-category.tex
\section{The tensor category of abelian group objects}
\label{sec:tensor-category}

Let $\E = \Sh(\cat{C}, \J)$, where $(\cat{C}, \J)$ is a site, and write
$\sh{(-)}$ for the sheafification functor. Given any sheaf
$S$ on $\cat{C}$, we define the presheaf $\pfree{S}$ of abelian groups by
composition
\[
  \cat{C}^{\op} \xrightarrow{\ S\ } \Set \xrightarrow{\ \Z[-]\ } \Ab,
\]
where $\Z[-]$ is the free abelian group functor. In general, $\pfree{S}$ fails
to be a sheaf. We set
\[
  \free{S} = \sh{\pfree{S}} \in \Ab(\E).
\]
Any such sheaf is called a \emph{free sheaf}.

\begin{proposition}\label{prop:free-presentation}
  The class of free sheaves is closed under direct sums, and every sheaf of
  abelian groups $F \in \Ab(\E)$ is the cokernel of a morphism between two
  free sheaves.
\end{proposition}

\begin{proof}
  Indeed, $\bigoplus_{i \in I} \free{S_i} \cong \free{\coprod_{i \in I} S_i}$.
  Given $F \in \Ab(\E)$, see $F$ as a set-valued sheaf and consider $\free{F}$.
  There is a canonical epimorphism
  \[
    \phi \colon \free{F} \longrightarrow F
  \]
  given by the $\Z$-linear extension of the identity. The sheaf $\ker \phi$ may
  not be free, but the same process yields an exact sequence
  \[
    \free{\ker \phi} \xrightarrow{\ \tilde{\phi}\ } \free{F} \xrightarrow{\ \phi\ } F \longrightarrow 0,
  \]
  where $\tilde{\phi}$ is the composite of the canonical epimorphism
  $\free{\ker\phi} \to \ker\phi$ with the inclusion $\ker\phi \hookrightarrow \free{F}$,
  exhibiting $F \cong \coker(\tilde{\phi})$.
\end{proof}

We denote by $\mathcal{U} \colon \Ab(\E) \to \E$ the forgetful functor. To
lighten the notation, we will often omit it, as in the proof above.

The category $\E$ has a symmetric monoidal structure induced by the direct
product:
\begin{enumerate}[label=(\roman*)]
  \item $S \otimes_{\Set} T \coloneqq S \times T$,
  \item $\one_{\otimes_{\Set}} = \one \in \E$.
\end{enumerate}

On $\Ab(\E)$ we consider the operation
\begin{align*}
  \tensor \colon \Ab(\E) \times \Ab(\E) &\longrightarrow \Ab(\E) \\
  (F, G) &\longmapsto \sh{(F \ptensor G)},
\end{align*}
where $F \ptensor G$ is the presheaf
\[
  c \longmapsto F(c) \tensor G(c).
\]

\begin{remark}\label{rem:internal-hom}
  For $G, H \in \Ab(\E)$, the presheaf
  \[
    \underline{\mathrm{Hom}}(G, H) \colon c \longmapsto
    \mathrm{Hom}\bigl(G|_c, H|_c\bigr)
  \]
  is again a sheaf of abelian groups, called the internal Hom of $\Ab(\E)$.
  The usual tensor--Hom adjunction for abelian groups, applied to sections,
  together with the universal property of sheafification, yields natural
  isomorphisms
  \[
    \mathrm{Hom}\bigl(F \tensor G, H\bigr) \cong
    \mathrm{Hom}\bigl(F, \underline{\mathrm{Hom}}(G, H)\bigr)
  \]
  and
  \[
    \sh{\bigl(\sh{P} \ptensor Q\bigr)} \cong \sh{\bigl(P \ptensor Q\bigr)}
  \]
  for $F, G, H \in \Ab(\E)$ and presheaves of abelian groups $P$, $Q$.
\end{remark}

\begin{lemma}\label{lem:tensor-cocontinuous}
  The bifunctor $\tensor$ is cocontinuous in both variables. More precisely,
  given diagrams $(C_i)_{i \in I}$ and $(D_j)_{j \in J}$ in $\Ab(\E)$, i.e.\
  functors $I \to \Ab(\E)$ and $J \to \Ab(\E)$, the canonical map
  \[
    \colim_{I \times J} \, (C_i \tensor D_j)
    \longrightarrow
    \colim_{I} C_i \tensor \colim_{J} D_j
  \]
  is an isomorphism.
\end{lemma}

\begin{proof}
  This follows from the tensor--$\underline{\mathrm{Hom}}$ adjunction, where
  $\underline{\mathrm{Hom}}$ is the internal Hom
  (Remark~\ref{rem:internal-hom}).
\end{proof}

\begin{lemma}\label{lem:inverse-image-free}
  Let $(f_*, f^*) \colon \D \to \E$ be a geometric morphism of topoi. Then
  $f^*$ restricts to a functor $f^* \colon \Ab(\E) \to \Ab(\D)$, left adjoint
  to $f_* \colon \Ab(\D) \to \Ab(\E)$, and the diagram
  \[
    \begin{tikzcd}
      \E \arrow[r, "\Z{[-]}"] \arrow[d, "f^*"'] & \Ab(\E) \arrow[d, "f^*"] \\
      \D \arrow[r, "\Z{[-]}"'] & \Ab(\D)
    \end{tikzcd}
  \]
  commutes up to a natural isomorphism
  $\psi_S \colon \free{f^*S} \to f^*(\free{S})$. Explicitly, $\psi_S$ is the
  $\Z$-linear extension of $f^*S \to f^*(\free{S})$, the image under $f^*$ of
  the canonical map $S \to \free{S}$.
\end{lemma}

\begin{proof}
  Since both $f^*$ and $f_*$ preserve finite products, they send abelian group
  objects to abelian group objects, and so the adjunction $f^* \dashv f_*$
  restricts to an adjunction between $\Ab(\E)$ and $\Ab(\D)$. Replacing the
  arrows in the above diagram by their right adjoints (i.e.\ $f^*$ by $f_*$ and
  $\Z[-]$ by the forgetful functor $\mathcal{U}$), the resulting diagram
  commutes, essentially by definition. The comparison isomorphism is the mate
  of the
  identification $f_* \circ \mathcal{U} = \mathcal{U} \circ f_*$, which can be
  seen to be $\psi$.
\end{proof}

\begin{proposition}\label{prop:tensor}
  The operation $\tensor$ defines a symmetric monoidal structure on $\Ab(\E)$
  with unit $\Z$, the constant sheaf. Furthermore, this makes the functor
  \[
    \Z[-] \colon \E \longrightarrow \Ab(\E)
  \]
  strong monoidal, and for any geometric morphism $(f_*, f^*) \colon \D \to \E$
  the induced functor $f^* \colon \Ab(\E) \to \Ab(\D)$ is also strong monoidal.
\end{proposition}

\begin{proof}
  The symmetric monoidal structure is readily verified by looking at the
  symmetric monoidal structure of $\Ab$, functoriality of $\sh{(-)}$, and
  Remark~\ref{rem:internal-hom}.

  The coherence maps that exhibit $\Z[-]$ as strong monoidal are given by (the
  induced map of)
  \begin{align*}
    \mu_{S,T} \colon \free{S} \tensor \free{T} &\longrightarrow \free{S \times T} \\
    \lambda s \otimes \mu t &\longmapsto \lambda\mu \cdot (s,t).
  \end{align*}
  These are invertible.

  We now prove the last item.

  The sheaf $F \tensor G$ represents bilinear maps: a morphism
  $F \tensor G \to H$ in $\Ab(\E)$ is the same as a morphism of sheaves
  $F \times G \to H$ that is bilinear on sections. This follows from the
  universal property of the tensor product of abelian groups, applied
  sectionwise, together with that of sheafification. Let
  $\beta_{F,G} \colon F \times G \to F \tensor G$ be the universal bilinear map.
  Since $f^*$ preserves finite limits, the map
  \[
    f^*(F) \times f^*(G) \cong f^*(F \times G)
    \xrightarrow{\ f^*(\beta_{F,G})\ } f^*(F \tensor G)
  \]
  is again bilinear (indeed, one can check the appropriate commutative
  diagrams). We let
  \[
    \theta_{F,G} \colon f^*(F) \tensor f^*(G) \longrightarrow f^*(F \tensor G)
  \]
  be the induced morphism. By construction, $\theta_{F,G}$ is natural in $F$
  and $G$ with respect to \emph{all} morphisms in $\Ab(\E)$, and the coherence
  axioms (associativity, unit and symmetry) hold, since in each case both
  composites are induced by the same multilinear map; for instance, both sides
  of the associativity axiom are induced by $f^*$ of the universal trilinear map
  $F \times G \times H \to F \tensor G \tensor H$. The unit isomorphism is
  $\psi_{\one}^{-1} \colon f^*(\Z) = f^*(\free{\one}) \cong \free{f^*(\one)} =
  \free{\one} = \Z$.

  It remains to show that $\theta_{F,G}$ is an isomorphism. First, let $S, T \in \E$.
  The functor $f^*$ preserves finite limits, hence there is a canonical
  isomorphism $c \colon f^*(S \times T) \to f^*(S) \times f^*(T)$. Using the
  isomorphisms $\psi$ of Lemma~\ref{lem:inverse-image-free}, we get a diagram
  \[
    \begin{tikzcd}[column sep=large]
      f^*\bigl(\free{S}\bigr) \tensor f^*\bigl(\free{T}\bigr)
        \arrow[d, "\theta_{\free{S},\free{T}}"']
        & \free{f^*(S)} \tensor \free{f^*(T)}
          \arrow[l, "\psi_S \otimes \psi_T"', "\cong"]
          \arrow[d, "\mu_{f^*(S), f^*(T)}", "\cong"'] \\
      f^*\bigl(\free{S} \tensor \free{T}\bigr) \arrow[r, phantom, "\cong"]
        & \free{f^*(S) \times f^*(T)}
    \end{tikzcd}
  \]
  where the bottom identification is the composite
  \begin{align*}
    f^*(\free{S} \tensor \free{T})
    &\xrightarrow{\ f^*(\mu_{S,T})\ } f^*(\free{S \times T})
    \xrightarrow{\ \psi_{S \times T}^{-1}\ } \free{f^*(S \times T)} \\
    &\xrightarrow{\ \Z[c]\ } \free{f^*(S) \times f^*(T)}.
  \end{align*} Checking on
  generators, both vertical maps send $s \otimes t$ to $(s,t)$, so the square
  commutes and $\theta_{\free{S}, \free{T}}$ is an isomorphism.

  Now let $F, G \in \Ab(\E)$ be arbitrary. By
  Proposition~\ref{prop:free-presentation}, we can write
  \[
    F = \coker\bigl(g \colon \free{S_1} \to \free{S_2}\bigr)
    \quad \text{and} \quad
    G = \coker\bigl(h \colon \free{T_1} \to \free{T_2}\bigr),
  \]
  that is, $F = \colim_i \free{S_i}$ and $G = \colim_j \free{T_j}$, where the
  colimits are taken over the diagrams $\free{S_1} \rightrightarrows \free{S_2}$
  given by $g$ and $0$, and $\free{T_1} \rightrightarrows \free{T_2}$ given by
  $h$ and $0$. Since $f^*$ preserves colimits (it is a left adjoint by
  Lemma~\ref{lem:inverse-image-free}), Lemma~\ref{lem:tensor-cocontinuous}
  (in $\Ab(\D)$ and in $\Ab(\E)$) gives the horizontal isomorphisms in
  \[
    \begin{tikzcd}[column sep=small]
      f^*(F) \tensor f^*(G) \arrow[d, "\theta_{F,G}"'] \arrow[r, "\cong"]
        & \colim_{(i,j)} f^*\bigl(\free{S_i}\bigr) \tensor f^*\bigl(\free{T_j}\bigr)
          \arrow[d, "\colim \theta_{\free{S_i}, \free{T_j}}"] \\
      f^*(F \tensor G) \arrow[r, "\cong"]
        & \colim_{(i,j)} f^*\bigl(\free{S_i} \tensor \free{T_j}\bigr)
    \end{tikzcd}
  \]
  The square commutes by naturality of $\theta$ with respect to the structure
  maps of the diagrams (here it is essential that $\theta$ is natural with
  respect to arbitrary homomorphisms, such as $g$ and $h$). The right vertical
  map is a colimit of isomorphisms, hence an isomorphism, and therefore so is
  $\theta_{F,G}$.
\end{proof}

Hence, the assignment $\E \mapsto \Ab(\E)$ gives a ``functor'' between the
``categories''
\begin{align*}
  \Ab \colon \Topoi^{\op} &\longrightarrow (\AbCat, \otimes) \\
  (f_*, f^*) &\longmapsto f^*.
\end{align*}

%% file: sections/04-coalgebras.tex
\section{Coalgebras and group-like elements}
\label{sec:coalgebras}

In any symmetric monoidal abelian category $(\A, \otimes, \unit)$, a
\emph{coalgebra object} is an object $A \in \A$ with a \emph{comultiplication}
map $\Delta \colon A \to A \otimes A$ and a \emph{counit}
$\varepsilon \colon A \to \unit$ that make the diagrams
\[
  \begin{tikzcd}
    A \arrow[r, "\Delta"] \arrow[d, "\Delta"'] & A \otimes A \arrow[d, "\Delta \otimes \id"] \\
    A \otimes A \arrow[r, "\id \otimes \Delta"'] & A \otimes A \otimes A
  \end{tikzcd}
\]
and
\[
  \begin{tikzcd}[column sep=large]
    A \arrow[r, "\Delta"] \arrow[d, "\Delta"'] \arrow[dr, "\id" description]
      & A \otimes A \arrow[d, "\id \otimes \varepsilon"] \\
    A \otimes A \arrow[r, "\varepsilon \otimes \id"']
      & \unit \otimes A \cong A \cong A \otimes \unit
  \end{tikzcd}
\]
commute.

As an example, $\Z[S]$ has a coalgebra structure given by the linear extension
of $\Delta \colon s \mapsto s \otimes s$ and $\varepsilon(s) = 1$ for all
$s \in S$.

A \emph{coalgebra morphism} is a map that commutes with the structural maps in
the obvious ways.

If $\A$ is $\Ab$ or $\Mod{R}$ (any concrete category would do; we restrict
ourselves for simplicity), one can form the \emph{group-like elements} of any
coalgebra $A$ by setting
\[
  \Gr A = \{\, a \in A \mid \Delta(a) = a \otimes a,\ \varepsilon(a) = 1 \,\} \in \Set.
\]
The most important example is the following.

\begin{lemma}\label{lem:Gr-free}
  For every set $S$, the canonical map $S \to \Gr\bigl(\Z[S]\bigr)$ is a
  bijection; that is,
  \[
    \Gr\bigl(\Z[S]\bigr) \cong S.
  \]
\end{lemma}

\begin{proof}
  Let $a = \sum_i r_i s_i \in \Gr(\Z[S])$ with $r_i \in \Z$ and $s_i \in S$
  pairwise distinct. Then
  \[
    a \otimes a = \sum_{i,j} r_i r_j \, s_i \otimes s_j
    = \sum_i r_i \, s_i \otimes s_i = \Delta(a).
  \]
  This implies
  \[
    \begin{cases}
      r_i r_j = 0 & (i \neq j), \\
      r_i^2 = r_i,
    \end{cases}
  \]
  hence some $r_i$ is equal to $1$ and all others are $0$, because of the
  condition $\varepsilon(a) = 1$. Then $a = s_i$ for a unique $s_i \in S$.
\end{proof}

\begin{remark}\label{rem:idempotents}
  The same holds in $\Mod{R}$, for $R$ commutative, as long as $R$ has no
  nontrivial idempotents.
\end{remark}

Given any $(\A, \otimes, \unit)$ as above, set $\coalg(\A)$ to be the category
of coalgebra objects and coalgebra morphisms.

Back to the topos $\E$.

\begin{proposition}\label{prop:group-like-adjunction}
  \leavevmode
  \begin{enumerate}[label=(\arabic*)]
    \item For all $S \in \E$, the sheaf $\free{S}$ has a natural coalgebra
      structure with respect to $(\tensor, \Z)$.
    \item The group-like element construction yields a functor
      \[
        \Gr \colon \coalg\bigl(\Ab(\E)\bigr) \longrightarrow \E
      \]
      that is right adjoint to $\Z[-] \colon \E \to \coalg\bigl(\Ab(\E)\bigr)$.
  \end{enumerate}
\end{proposition}

\begin{proof}
  \leavevmode
  \begin{enumerate}[label=(\arabic*), wide]
    \item Given $S \in \E$, define $\Delta$ as the image by $\Z[-]$ of the
      diagonal map:
      \[
        \Delta = \Z[\mathrm{diag}] \colon \free{S} \longrightarrow
        \free{S \times S} \cong \free{S} \tensor \free{S}.
      \]
      And define the counit to be the image by $\Z[-]$ of the unique map
      $S \to \one$:
      \[
        \varepsilon = \Z[S \to \one] \colon \free{S} \longrightarrow \free{\one} \cong \Z.
      \]
      It is routine to verify the axioms of a coalgebra.

    \item Given any $A \in \coalg(\Ab(\E))$, we can mimic the definition of $\Gr$:
      \begin{enumerate}[label=(\roman*)]
        \item Define a map $\Delta_{\can} \colon A \to A \tensor A$ (of sheaves of
          sets) by the induced map of presheaves given by $s \mapsto s \otimes s$
          on sections. Set
          \[
            \widetilde{A} = \mathrm{Eq}\Bigl(
            \begin{tikzcd}[ampersand replacement=\&]
              A \arrow[r, shift left, "\Delta"] \arrow[r, shift right, "\Delta_{\can}"'] \& A \tensor A
            \end{tikzcd}
            \Bigr),
          \]
          where the equalizer is taken in $\E$.
        \item Define $\varepsilon_{\can} \colon A \to \Z$ by
          \[
            \varepsilon_{\can} \colon A \longrightarrow \one \xrightarrow{\ 1\ } \Z,
          \]
          where $1 \colon \one \to \Z$ is the global section $1$.
      \end{enumerate}
      And define $\Gr(A)$ to be
      \[
        \Gr(A) \coloneqq \mathrm{Eq}\Bigl(
        \begin{tikzcd}[ampersand replacement=\&]
          \widetilde{A} \arrow[r, shift left, "\varepsilon"] \arrow[r, shift right, "\varepsilon_{\can}"'] \& \Z
        \end{tikzcd}
        \Bigr).
      \]

      \begin{claim}
        This yields a functor
        \[
          \Gr \colon \coalg\bigl(\Ab(\E)\bigr) \longrightarrow \E.
        \]
      \end{claim}

      Indeed, assume $f \colon A \to B$ is a map of coalgebras. Then the diagram
      \[
        \begin{tikzcd}[column sep=large]
          A \arrow[r, shift left, "\Delta_A"] \arrow[r, shift right, "\Delta_{\can}"']
            \arrow[d, "f"'] & A \tensor A \arrow[d, "f \otimes f"] \\
          B \arrow[r, shift left, "\Delta_B"] \arrow[r, shift right, "\Delta_{\can}"']
            & B \tensor B
        \end{tikzcd}
      \]
      commutes, essentially by definition. This yields a map
      $\tilde{f} \colon \widetilde{A} \to \widetilde{B}$. Similarly, the diagram
      \[
        \begin{tikzcd}[column sep=large]
          \widetilde{A} \arrow[r, shift left, "\varepsilon_A"] \arrow[r, shift right, "\varepsilon_{\can}"']
            \arrow[d, "\tilde{f}"'] & \Z \arrow[d, "\id"] \\
          \widetilde{B} \arrow[r, shift left, "\varepsilon_B"] \arrow[r, shift right, "\varepsilon_{\can}"']
            & \Z
        \end{tikzcd}
      \]
      commutes, giving $\Gr(f) \colon \Gr(A) \to \Gr(B)$. The functor
      properties are straightforward.

      We check the adjoint property. Let $S \in \E$ and
      $A \in \coalg(\Ab(\E))$. Given $f \colon \free{S} \to A$ a morphism of
      coalgebras, one gets
      \[
        \Gr(f) \colon \Gr\bigl(\free{S}\bigr) \longrightarrow \Gr(A).
      \]

      \begin{claim}
        The canonical map $S \to \free{S}$ factors through
        $\Gr(\free{S}) \subseteq \free{S}$, and yields a natural transformation
        \[
          \eta \colon \id \longrightarrow \mathord{\Gr} \circ \Z[-].
        \]
      \end{claim}

      \begin{proof}
        On sections, the canonical map sends $s$ to the generator $s$, which
        satisfies $\Delta(s) = s \otimes s$ and $\varepsilon(s) = 1$ by
        definition of the coalgebra structure on $\free{S}$. Naturality follows
        from the naturality of $S \to \free{S}$.
      \end{proof}

      Hence, we get $\alpha \coloneqq \Gr(f) \circ \eta_S \colon S \to \Gr(A)$.
      On the other hand, starting with $g \colon S \to \Gr(A)$ and applying
      $\Z[-]$ to the composition
      \[
        S \xrightarrow{\ g\ } \Gr(A) \xhookrightarrow{\ i\ } A,
      \]
      we get a map $\Z[i \circ g] \colon \free{S} \to \free{A}$, and composing
      with the canonical map we get
      \[
        \beta \colon \free{S} \longrightarrow \free{A} \longrightarrow A.
      \]
      One can check that $\alpha$ and $\beta$ are inverse to each other. \qedhere
  \end{enumerate}
\end{proof}

\begin{remark}\label{rem:Gr-inverse-image}
  For any geometric morphism $(f_*, f^*) \colon \D \to \E$, the diagram
  \[
    \begin{tikzcd}
      \coalg\bigl(\Ab(\E)\bigr) \arrow[r, "\Gr"] \arrow[d, "f^*"'] & \E \arrow[d, "f^*"] \\
      \coalg\bigl(\Ab(\D)\bigr) \arrow[r, "\Gr"'] & \D
    \end{tikzcd}
  \]
  commutes up to natural isomorphism. Here the left vertical arrow is induced
  by the strong monoidal functor $f^* \colon \Ab(\E) \to \Ab(\D)$ of
  Proposition~\ref{prop:tensor}.
\end{remark}

\begin{proof}
  By definition of $\Gr$, the object $\widetilde{A}$ is the equalizer of
  $\Delta$ and $\Delta_{\can}$. Since $f^*$ preserves finite limits, and it is
  not hard to see that it maps $\Delta_{\can}$ to $\Delta_{\can}$ (the map
  $\Delta_{\can}$ is the diagonal $A \to A \times A$ followed by the universal
  bilinear map $A \times A \to A \tensor A$, through which $\theta$ is defined),
  one gets $f^*(\widetilde{A}) \cong \widetilde{f^*A}$. Similarly, the second
  equalizer is respected, since $f^*$ also preserves the unit $\Z$ and the
  terminal object $\one$. Hence $f^*(\Gr A) \cong \Gr(f^*A)$, naturally in $A$.
\end{proof}

In some sense, the category $\coalg(\Ab(\E))$ encodes information about $\E$.

\begin{question}
  Can we recover $\E$ from $\coalg(\Ab(\E))$?
\end{question}

In the next section we address this when $\E$ has \emph{enough points}.

%% file: sections/05-points.tex
\section{Points as fiber functors}
\label{sec:points}

To motivate our approach, recall that if $G$ is a, say finite, group, classical
Tannaka duality tells us that one can recover $G$ from $(\Rep_{\C}(G), \otimes)$
provided one also remembers $\mathcal{U} \colon \Rep_{\C}(G) \to \Vect_{\C}$, the
forgetful functor, also called a \emph{fiber functor}.

If $\BG$ is the category with one object $*$ and $\mathrm{Hom}(*,*) = G$, in the
topos of $G$-equivariant sheaves on $*$, the
forgetful functor corresponds to the stalk
\[
  F \longmapsto F(*).
\]

If we consider sheaves on a discrete groupoid
$\G = \G_1 \rightrightarrows \G_0$, picking any point $p$ yields a fiber functor
$\Rep_{\C}(\G) \to \Vect_{\C}$. However, if $\G$ is disconnected, one point is
not enough to recover $\G$ (up to equivalence): one needs a collection
$\{p_i\}_{i \in \pi_0(\G)}$ of points. Then
the family of induced functors is \emph{jointly conservative}.

If $\E$ is a topos with enough points, then a theorem of Butz and
Moerdijk~\cite{ButzMoerdijk} says there exists a topological groupoid
$\G \rightrightarrows X$ so that $\E \simeq \Sh_{\G}(X)$.

Actually, the construction starts with a jointly conservative family (set) of
points $\{p_i\}$, and, in some sense, these points end up corresponding to stalks
\begin{align*}
  \Sh_{\G}(X) &\longrightarrow \Set \\
  F &\longmapsto F_x.
\end{align*}

From now on, fix $\E$ a topos \emph{with enough points}. Note that by
Proposition~\ref{prop:tensor}, $p_i^*$ is strong monoidal.

\begin{proposition}\label{prop:unit-iso}
  In this setting, the composition $\mathord{\Gr} \circ \Z[-] \colon \E \to \E$ is
  naturally isomorphic to the identity.
\end{proposition}

\begin{proof}
  We already constructed a natural transformation
  $\eta \colon \id \to \mathord{\Gr} \circ \Z[-]$. To check that it is an isomorphism, we
  pick a jointly conservative family of points $\{p_i\}_{i \in I}$. Then, for
  each $S \in \E$, the map $p_i^*\eta_S$ corresponds to the canonical map
  \[
    p_i^*S \longrightarrow \Gr\bigl(\Z[p_i^*S]\bigr),
  \]
  which is an isomorphism for all $i$ by Lemma~\ref{lem:Gr-free}.
\end{proof}

Here we implicitly used the fact that $p_i^*$ commutes with the functor
$\Z[-]$ (Lemma~\ref{lem:inverse-image-free}), compatibly with the coalgebra
structures:

\begin{corollary}\label{cor:inverse-image-coalg}
  Let $(f_*, f^*) \colon \D \to \E$ be a geometric morphism of topoi and
  $S \in \E$. Then
  $\psi_S \colon \free{f^*S} \to f^*(\free{S})$ is an isomorphism of
  coalgebras in $\Ab(\D)$, where $f^*(\free{S})$ carries the coalgebra
  structure induced by the strong monoidal functor $f^*$.
\end{corollary}

\begin{proof}
  The counit of $\free{S}$ is $\Z[S \to \one]$, so compatibility with the
  counits follows from the naturality of $\psi$ along $S \to \one$, together
  with the definition of the unit isomorphism $f^*(\Z) \cong \Z$ via
  $\psi_{\one}$. The comultiplication of $\free{S}$ is
  $\mu_{S,S}^{-1} \circ \Z[\mathrm{diag}]$. Compatibility with it follows
  from the naturality of $\psi$ along the diagonal $S \to S \times S$, the fact
  that $f^*$ sends the diagonal of $S$ to the diagonal of $f^*S$ (up to the
  canonical isomorphism $c$), and the commutative square in the proof of
  Proposition~\ref{prop:tensor}, which says that $\psi$ is compatible with
  $\mu$ and $\theta$.
\end{proof}

Hence there is an ``embedding''
\[
  \E \xhookrightarrow{\ \Z[-]\ } \coalg\bigl(\Ab(\E)\bigr),
\]
and we can reduce our problem to characterizing the essential image of $\Z[-]$.

\begin{theorem}\label{thm:points}
  The following are equivalent for $A \in \coalg(\Ab(\E))$:
  \begin{enumerate}[label=(\roman*)]
    \item For some jointly conservative family $\{p_i\}_{i \in I}$, the canonical
      map
      \[
        \Z\bigl[\Gr\bigl(p_i^*(A)\bigr)\bigr] \longrightarrow p_i^*A
      \]
      is an isomorphism for all $i \in I$.
    \item For \emph{any} jointly conservative family $\{q_j\}_{j \in J}$, the
      canonical map
      \[
        \Z\bigl[\Gr\bigl(q_j^*(A)\bigr)\bigr] \longrightarrow q_j^*A
      \]
      is an isomorphism for all $j \in J$.
    \item For all points $p$, the canonical map
      \[
        \Z\bigl[\Gr\bigl(p^*(A)\bigr)\bigr] \longrightarrow p^*A
      \]
      is an isomorphism.
    \item The canonical map
      \[
        \Z\bigl[\Gr(A)\bigr] \longrightarrow A
      \]
      is an isomorphism.
  \end{enumerate}
\end{theorem}

\begin{proof}
  It is clear that (i) is equivalent to (iv), since $\{p_i\}_{i \in I}$ is
  jointly conservative. From this, (ii) and (iii) are immediate.
\end{proof}

Hence, given such a family $\{p_i^* \colon \Ab(\E) \to \Ab\}_{i \in I}$, one
can set
\begin{align*}
  \Free\bigl(\Ab(\E)\bigr) = \Bigl\{\, A \in \coalg\bigl(\Ab(\E)\bigr)
  \ \Big|\ {} & \Z\bigl[\Gr\bigl(p_i^*(A)\bigr)\bigr] \to p_i^*(A) \\
  & \text{is an isomorphism for all } i \in I \,\Bigr\}.
\end{align*}
And, essentially by construction,
\[
  \E \simeq \Free\bigl(\Ab(\E)\bigr),
\]
and the category on the right-hand side does not depend on the family
$\{p_i^*\}$.

That is to say, points of $\E$ then determine a distinguished subcategory of
coalgebras, which we refer to as \emph{free} coalgebras. The knowledge of
$(\Ab(\E),\allowbreak \otimes,\allowbreak \Z)$ together with $\Free(\Ab(\E))$, which is in turn
determined by any jointly conservative family, is enough to reconstruct $\E$.

We now also give a characterization of those functors that arise as, and
determine, geometric morphisms between topoi with enough points; in particular,
points of $\E$. By a \emph{tensor functor} we mean a strong monoidal functor;
in particular, a tensor functor $F \colon \Ab(\E) \to \Ab(\D)$ comes with an
isomorphism $F(\Z) \cong \Z$.

\begin{theorem}\label{thm:fiber-functors}
  Let $\D$, $\E$ be topoi with enough points, and let
  $F \colon \Ab(\E) \to \Ab(\D)$ be an additive tensor functor that:
  \begin{enumerate}[label=(\roman*)]
    \item is exact;
    \item preserves all small colimits;
    \item maps $\Free(\Ab(\E))$ into $\Free(\Ab(\D))$. More precisely, for any
      $A \in \Free(\Ab(\E))$, the canonical map
      \[
        \Z\bigl[\Gr\bigl(F(A)\bigr)\bigr] \longrightarrow F(A)
      \]
      is an isomorphism.
  \end{enumerate}
  Then there exists a unique geometric morphism $(f_*, f^*) \colon \D \to \E$
  such that
  \[
    f^*|_{\Ab(\E)} \cong F.
  \]
\end{theorem}

\begin{remark}
  Taking $\D = \Set$, Theorem~\ref{thm:fiber-functors} characterizes the points
  of $\E$: they correspond to the exact, cocontinuous tensor functors
  $\Ab(\E) \to \Ab$ satisfying (iii).
\end{remark}

\begin{proof}[Proof of Theorem~\ref{thm:fiber-functors}]
  Let $F$ satisfy (i)--(iii). It induces a functor
  \[
    F \colon \Free\bigl(\Ab(\E)\bigr) \longrightarrow \Free\bigl(\Ab(\D)\bigr).
  \]
  Note that, by Lemma~\ref{lem:inverse-image-free}, every free sheaf
  $\free{S}$ lies in $\Free(\Ab(\E))$. Precomposing with
  $\Z[-] \colon \E \to \Free(\Ab(\E))$ and post-composing with $\Gr$, we get a
  functor
  \[
    f^* \colon \E \longrightarrow \D.
  \]
  Since $\E$ and $\D$ are Grothendieck topoi, we can use Freyd's special
  adjoint functor theorem \cite[Theorem~V.8.2, dual form]{MacLaneCWM} (its
  hypotheses hold for Grothendieck topoi; see \cite[Appendix]{MacLaneMoerdijk})
  to conclude that $f^*$ is the inverse image of a
  geometric morphism precisely if it preserves finite limits and arbitrary
  colimits.

  \begin{claim}
    $f^*$ preserves finite limits and arbitrary colimits.
  \end{claim}

  Since $F$ is a tensor functor, $f^*$ preserves finite products. Indeed,
  \begin{align*}
    f^*(A \times B) &\coloneqq \Gr\bigl(F(\Z[A \times B])\bigr)
      \cong \Gr\bigl(F(\free{A} \tensor \free{B})\bigr) \\
    &\cong \Gr\bigl(F(\free{A}) \tensor F(\free{B})\bigr)
      \cong \Gr\bigl(F(\free{A})\bigr) \times \Gr\bigl(F(\free{B})\bigr) \\
    &\cong f^*(A) \times f^*(B).
  \end{align*}
  Here we implicitly used the fact that $\Gr \colon \Free(\Ab(\D)) \to \D$
  preserves products. Note that $f^*(\one_{\E}) \cong \one_{\D}$, since $F$
  maps $\Z$ to $\Z$ by definition.

  Let $g, h \in \mathrm{Hom}_{\E}(A, B)$. Note that
  $\Z[\mathrm{Eq}(g, h)]$ can be seen as the kernel of the map
  \[
    \free{A} \longrightarrow \free{A} \tensor \free{B}
  \]
  given by $(\id \otimes \Z[g] - \id \otimes \Z[h]) \circ \Delta$. This can be
  checked when $A$ and $B$ are sets, and the natural comparison map is seen to
  be an isomorphism using points. Then, by exactness and tensoriality of $F$,
  one can see that $F$ preserves this equalizer, so that
  $F(\Z[\mathrm{Eq}(g, h)]) \cong \Z[\mathrm{Eq}(f^*g, f^*h)]$ by the same
  observation in $\D$. Applying $\Gr$, the claim follows.

  To show that $f^*$ preserves arbitrary colimits, let $(S_i)_{i \in I}$ be a
  diagram $I \to \E$. The functor $\Z[-] \colon \E \to \Free(\Ab(\E))$ is
  cocontinuous. The functor $F$ is cocontinuous as a functor
  $\Ab(\E) \to \Ab(\D)$, but by the same reasoning as above it is also
  cocontinuous when restricted to $\Free(\Ab(\E)) \to \Free(\Ab(\D))$.
  Finally, $\Gr$ is cocontinuous when applied to free objects: by (iii) and the
  naturality of the counit of the adjunction $\Z[-] \dashv \Gr$, the diagram
  $\bigl(F(\free{S_i})\bigr)_{i \in I}$ is isomorphic to
  $\bigl(\Z[X_i]\bigr)_{i \in I}$, where $X_i = f^*(S_i)$. Its colimit is
  $\Z[\colim_i X_i]$, and $\mathord{\Gr} \circ \Z[-] \cong \id$ on $\D$ by
  Proposition~\ref{prop:unit-iso}.

  \begin{claim}
    $f^*|_{\Ab(\E)} \cong F$.
  \end{claim}

  Given $A \in \Ab(\E)$, note that $f^*A$ is naturally an abelian group
  object, since $f^*$ preserves finite products (first claim). We can write
  $f^*A$ as a chain
  \[
    A \longmapsto \free{A} \longmapsto F(\free{A}) \longmapsto
    \Gr\bigl(F(\free{A})\bigr).
  \]
  We want $\kappa \colon f^*|_{\Ab(\E)} \to F$. The logical step to achieve
  this is to use the canonical map $\phi_A \colon \free{A} \to A$ in $\Ab(\E)$
  to get
  \[
    F(\phi_A) \colon F(\free{A}) \longrightarrow F(A).
  \]
  However, we have a free candidate for the kernel of $\free{A} \to A$. To wit,
  consider the sequence
  \[
    \Z[A \times A] \oplus \Z \xrightarrow{\ \rho_A\ } \free{A}
    \xrightarrow{\ \phi_A\ } A \longrightarrow 0,
  \]
  where $\rho_A$ sends $(a,b)$ to $[a+b] - [a] - [b]$ and $1$ to $[0]$.
  Applying $F$, we get an exact sequence
  \[
    F(\Z[A \times A]) \oplus \Z \longrightarrow F(\free{A}) \longrightarrow
    F(A) \longrightarrow 0.
  \]
  By (iii) and the tensoriality of $F$, we get
  \[
    \Z[f^*A \times f^*A] \oplus \Z \xrightarrow{\ \tilde{\rho}_A\ } \Z[f^*A]
    \xrightarrow{\ \tilde{\phi}_A\ } F(A) \longrightarrow 0.
  \]
  Note that $\tilde{\rho}_A$ corresponds also to the map
  $(a,b) \mapsto [a+b] - [a] - [b]$. One way to see this is via the
  naturality of the isomorphisms in (iii), which follows from the
  functoriality of $\Z[-]$ and $\Gr$, and the fact that $f^*$ preserves group
  structures and projections. This implies, for example using points, that
  \[
    \kappa_A \colon \Gr\bigl(F(\free{A})\bigr) \longrightarrow F(A),
  \]
  defined as above, is a natural isomorphism of abelian group objects.

  \begin{claim}
    $f^*$ is unique up to isomorphism.
  \end{claim}

  We show something stronger: if $(f_*, f^*) \colon \D \to \E$ is a geometric
  morphism, then
  \[
    f^* \cong \bigl(f^*|_{\Ab(\E)}\bigr)^*,
  \]
  where we mean that starting from $f^*|_{\Ab(\E)}$ and doing the process
  above, we get $f^*$ back. Observe that $(f^*|_{\Ab(\E)})^*$ is given on
  objects by
  \[
    S \longmapsto \free{S} \longmapsto f^*(\free{S}) \longmapsto
    \Gr\bigl(f^*(\free{S})\bigr).
  \]
  But we constructed natural isomorphisms
  \[
    f^* \circ \Z[-] \longrightarrow \Z[-] \circ f^*
    \quad \text{and} \quad
    \mathord{\Gr} \circ \Z[-] \longrightarrow \id
  \]
  (Corollary~\ref{cor:inverse-image-coalg} and
  Proposition~\ref{prop:unit-iso}).
\end{proof}

\begin{corollary}\label{cor:Ab-functor}
  Let $\Topoi^{\mathrm{pts}}$ be the ``category'' of topoi with enough points.
  Then
  \[
    \Ab \colon \bigl(\Topoi^{\mathrm{pts}}\bigr)^{\op} \longrightarrow
    (\AbCat, \otimes)
  \]
  is fully faithful onto those functors satisfying (i)--(iii), up to
  isomorphism.
\end{corollary}

In the next section, we try to describe the ``essential image'' of this
functor.

%% file: sections/06-krein.tex
\section{Krein recognition}
\label{sec:krein}

We now want to tackle the ``Krein'' part of the problem:

\begin{question}
  When is a tensor abelian category $(\A, \otimes, \unit)$ equivalent to
  $(\Ab(\E),\allowbreak \tensor,\allowbreak \Z)$ for some topos $\E$?
\end{question}

For simplicity, as before, we will assume we have ``points''. Assume that
$(\A, \otimes, \unit)$ satisfies:
\begin{enumerate}[label=(\arabic*)]
  \item there exists a jointly conservative family
    $\{p_i^* \colon \A \to \Ab\}_{i \in I}$ of functors that:
    \begin{enumerate}[label=(\alph*)]
      \item are additive and tensorial;
      \item preserve finite limits and arbitrary colimits;
    \end{enumerate}
  \item $\otimes$ commutes with colimits;
  \item $\A$ has small colimits.
\end{enumerate}
Let $\coalg(\A)$ be the category of coalgebra objects of $\A$, and let
$\Free(\A)$ be the full subcategory of $\coalg(\A)$ consisting of those $A$ such
that
\[
  \Z\bigl[\Gr\bigl(p_i^* A\bigr)\bigr] \longrightarrow p_i^* A
\]
is an isomorphism for all $i \in I$. From now on we write
$\E \coloneqq \Free(\A)$,
\[
  \iota \colon \E \longrightarrow \A
\]
for the inclusion (forgetful) functor, and
\[
  \tilde{p}_i^* \coloneqq \mathord{\Gr} \circ p_i^* \circ \iota \colon \E \longrightarrow \Set,
  \qquad i \in I,
\]
for the induced functors (``points'') of $\E$.

\subsection*{When is $\Free(\A)$ a topos?}

The first step is to understand under what conditions $\Free(\A)$ is a
(Grothendieck) topos. We use Giraud's axioms
\cite[Appendix]{MacLaneMoerdijk}: a locally small category $\E$ with finite
limits is a Grothendieck topos if and only if:
\begin{enumerate}[label=(\roman*)]
  \item $\E$ has all small coproducts, and they are disjoint and stable under
    pullback;
  \item every epimorphism is a coequalizer;
  \item every equivalence relation $R \rightrightarrows E$ is a kernel pair and
    has a quotient;
  \item every exact fork $R \rightrightarrows E \to Q$ is stably exact;
  \item $\E$ has a small set of objects that generate $\E$.
\end{enumerate}
Let us try to prove these.

\medskip
\noindent\textbf{(0) $\E$ has finite limits.}

\smallskip
\noindent\emph{(0.a) Terminal object.} Indeed, $\unit \in \Free(\A)$, and for
all $A \in \coalg(\A)$ there exists a unique coalgebra map $f \colon A \to \unit$,
namely $f = \varepsilon_A$. It is a coalgebra map, since the diagram
\[
  \begin{tikzcd}
    A \arrow[r, "\varepsilon_A"] \arrow[d, "\Delta_A"'] & \unit \arrow[d, "\cong"] \\
    A \otimes A \arrow[r, "\varepsilon_A \otimes \varepsilon_A"'] & \unit \otimes \unit
  \end{tikzcd}
\]
commutes, and the counit of $\unit$ is the identity. Conversely, if
$f \colon A \to \unit$ is a coalgebra map, then
$\varepsilon_{\unit} \circ f = \varepsilon_A$, and since
$\varepsilon_{\unit} = \id$, we get $f = \varepsilon_A$. So $\unit \in \E$ is
terminal.

\smallskip
\noindent\emph{(0.b) Products.} Let $A, B \in \Free(\A)$.

\begin{claim}
  $A \otimes B \in \Free(\A)$, and it is a product of $A$ and $B$ in
  $\E = \Free(\A)$.
\end{claim}

Let
\begin{align*}
  \Delta &\colon A \otimes B \xrightarrow{\ \Delta_A \otimes \Delta_B\ }
  (A \otimes A) \otimes (B \otimes B) \xrightarrow{\ \cong\ }
  (A \otimes B) \otimes (A \otimes B), \\
  \varepsilon &\colon A \otimes B \xrightarrow{\ \varepsilon_A \otimes \varepsilon_B\ }
  \unit \otimes \unit \xrightarrow{\ \cong\ } \unit.
\end{align*}
So $A \otimes B \in \coalg(\A)$. Also, the canonical map
\begin{align*}
  \Z\bigl[\Gr(p_i^*(A \otimes B))\bigr]
  &\to \Z\bigl[\Gr(p_i^* A) \times \Gr(p_i^* B)\bigr]
  \cong \Z\bigl[\Gr(p_i^* A)\bigr] \otimes \Z\bigl[\Gr(p_i^* B)\bigr] \\
  &\to p_i^* A \otimes p_i^* B \to p_i^*(A \otimes B)
\end{align*}
is an isomorphism, so $A \otimes B \in \Free(\A)$. The projections are
\[
  \pi_1 \colon A \otimes B \xrightarrow{\ \id \otimes \varepsilon_B\ }
  A \otimes \unit \cong A,
  \qquad
  \pi_2 \colon A \otimes B \xrightarrow{\ \varepsilon_A \otimes \id\ }
  \unit \otimes B \cong B.
\]
Let $C \in \Free(\A)$ with maps $f \colon C \to A$ and $g \colon C \to B$. Then
\[
  (f \otimes g) \circ \Delta_C \colon C \longrightarrow A \otimes B,
\]
and $\pi_1 \circ (f \otimes g) \circ \Delta_C = f$,
$\pi_2 \circ (f \otimes g) \circ \Delta_C = g$; this, as well as uniqueness, can
be checked on points.

\smallskip
\noindent\emph{(0.c) Equalizers.} Let $A \rightrightarrows B$, given by $f$
and $g$, be a diagram in $\Free(\A)$. Given
$\Z[S] \rightrightarrows \Z[T]$, given by $\Z[f]$ and $\Z[g]$, how do we
describe
\[
  \Z\bigl[\mathrm{Eq}(f, g)\bigr] =
  \Bigl\{\, \textstyle\sum a_j r_j \in \Z[S] \ \Big|\ f(r_j) = g(r_j) \,\Bigr\}?
\]
Consider
\[
  \varphi = \bigl((f - g) \otimes \id\bigr) \circ \Delta \colon
  \Z[S] \longrightarrow \Z[T] \otimes \Z[S].
\]
Then $\sum a_j r_j \in \ker \varphi$ (with the $r_j$ distinct and $a_j \neq 0$)
if and only if
\[
  \bigl((f - g) \otimes \id\bigr)\Bigl(\sum a_j\, r_j \otimes r_j\Bigr)
  = \sum a_j\, (f - g)(r_j) \otimes r_j = 0,
\]
which holds if and only if $f(r_j) = g(r_j)$ for all $j$. Hence we set
\[
  \mathrm{Eq}(A \rightrightarrows B) \coloneqq
  \ker\Bigl(\bigl((\iota(f) - \iota(g)) \otimes \id\bigr) \circ \Delta_A\Bigr)
  \subset \iota(A).
\]
This should be the equalizer in $\E$: since the $p_i^*$ are exact and
tensorial, they send it to the kernel computed above, which is
$\Z[\mathrm{Eq}]$. In particular, $\Delta_A$ restricts to a comultiplication on
it, it is free, and it satisfies the universal property, all of which can be
checked on points.

So $\E$ has finite limits.

\medskip
\noindent\textbf{(i.a) $\E$ has small coproducts, and actually small colimits.}
Let $(C_j)_{j \in J}$, i.e.\ $J \to \E$, be a diagram. Then $(C_j)_{j \in J}$
has a colimit
\[
  L \coloneqq \colim_{j \in J} C_j
\]
in $\A$. We claim that $L$ is naturally a free coalgebra. Since $\otimes_{\A}$
commutes with colimits, there is a map
\[
  L \longrightarrow \colim_{j \in J} (C_j \otimes C_j) \longrightarrow L \otimes L,
\]
given by the maps induced by the $\Delta_j \colon C_j \to C_j \otimes C_j$ (the
second map is the canonical one, using
$L \otimes L \cong \colim_{(j,k) \in J \times J} C_j \otimes C_k$). There is an
obvious counit
\[
  \varepsilon \colon L \longrightarrow \unit,
\]
given by the maps $\varepsilon_{C_j}$. One checks this forms a coalgebra
structure on $L$: two maps out of $L$ agree as soon as they agree on each
$C_j$, where coassociativity and counitality reduce to those of $C_j$. To check
it is free, observe that, after applying $\{p_i^*\}$, the colimit of diagrams of
the form $(\Z[-] \circ C_j)_{j \in J}$ is free in $\Ab$; here the transition
maps are of the form $\Z[g]$, since they are coalgebra maps between free
coalgebras. It is not hard to see that $L$ is a colimit in $\E$: the maps
$C_j \to L$ are coalgebra maps by construction, and given a cocone
$C_j \to D$ in $\E$, the induced map $L \to D$ in $\A$ is a coalgebra map,
again by checking on each $C_j$.

\medskip
\noindent\textbf{(i.b) Coproducts are disjoint.} The initial object of $\E$
is $0$. Let $A, B \in \E$. Then
\[
  A \sqcup B = A \oplus B,
\]
and the diagram
\[
  \begin{tikzcd}
    0 \arrow[r] \arrow[d] & A \arrow[d] \\
    B \arrow[r] & A \sqcup B
  \end{tikzcd}
\]
is a pullback. Furthermore, $A \hookrightarrow A \oplus B$ and
$B \hookrightarrow A \oplus B$ are monic. (Both can be checked on points.)

\medskip
\noindent\textbf{(i.c) Coproducts are stable under pullback.} Let
\[
  A = \bigsqcup_{\alpha} A_{\alpha} = \bigoplus_{\alpha} A_{\alpha} \in \E,
\]
and
let $A' \to A$. The natural map
\[
  \bigsqcup_{\alpha} A' \times_A A_{\alpha} \longrightarrow A'
\]
is an isomorphism. Indeed, use the jointly conservative family $\{\tilde{p}_i^*\}_{i \in I}$: the
corresponding map in $\Set$ is an isomorphism for all $i \in I$.

\medskip
\noindent\textbf{(ii) Every epimorphism in $\E$ is a coequalizer.} Let
$f \colon A \to B$ be an epimorphism in $\E$, and let
\[
  R \coloneqq A \times_B A \rightrightarrows A
\]
be its kernel pair, which exists by (0); it is an equivalence relation. By
(i.a), it has a coequalizer $\pi \colon A \to Q$ in $\E$, computed in $\A$.
Since $f$ coequalizes the two projections $R \rightrightarrows A$, it factors
as $f = \bar{f} \circ \pi$ for a unique $\bar{f} \colon Q \to B$. It suffices to
show that $\bar{f}$ is an isomorphism, and since the family
$\{\tilde{p}_i^*\}_{i \in I}$ is jointly
conservative, we may check this on points.

Since the functors $\tilde{p}_i^*$ preserve pullbacks and colimits (by
(i.a)), and hence epimorphisms, the map $\tilde{p}_i^* \bar{f}$ is the
comparison map between the quotient of $\tilde{p}_i^* A$ by the kernel pair
$\tilde{p}_i^* R$ of the surjection $\tilde{p}_i^* f$, namely
$\tilde{p}_i^* Q$, and $\tilde{p}_i^* B$. In $\Set$, this map is a
bijection. Hence $\bar{f}$ is an isomorphism, and $f$ is the coequalizer of
its kernel pair.

\medskip
\noindent\textbf{(iii) Every equivalence relation is a kernel pair and has a
quotient.} Let $R \rightrightarrows E$, given by $\partial_0$ and
$\partial_1$, be an equivalence relation in $\E$. This induces
\[
  \iota(R) \rightrightarrows \iota(E) \longrightarrow
  \mathrm{Coeq}\bigl(\iota(\partial_0), \iota(\partial_1)\bigr) \eqqcolon \iota(Q),
\]
which is a quotient in $\E$ by (i.a). Write $\pi \colon E \to Q$ for the
quotient map.

\begin{claim}
  $R \rightrightarrows E \xrightarrow{\pi} Q$ exhibits $(\partial_0, \partial_1)$
  as a kernel pair of $\pi$, i.e.\ the square
  \[
    \begin{tikzcd}
      R \arrow[r, "\partial_0"] \arrow[d, "\partial_1"'] & E \arrow[d, "\pi"] \\
      E \arrow[r, "\pi"'] & Q
    \end{tikzcd}
  \]
  is a pullback.
\end{claim}

One can check this using points, since
\[
  \Pi^* \colon \E \longrightarrow \Ab^I \longrightarrow \Set^I,
  \qquad
  \Pi^* = \bigl(\tilde{p}_i^*\bigr)_{i \in I},
\]
is conservative, and a conservative functor reflects all limits that it
preserves; pullbacks are finite limits. In $\Set$, every equivalence relation is
the kernel pair of its quotient. (Concretely: comparing the square with the
actual pullback $E \times_Q E$, the comparison map $R \to E \times_Q E$ is sent
to an isomorphism by every $\tilde{p}_i^*$, hence is an isomorphism.)

\medskip
\noindent\textbf{(iv) Every exact fork $R \rightrightarrows E \to Q$ is stably
exact.} This is analogous to the previous step, by using points, the fact
that colimits in $\E$ are computed in $\A$ (see (i.a)) and hence preserved by
the $\tilde{p}_i^*$, and the fact that a jointly conservative family reflects
the limits and colimits that it preserves.

\medskip
\noindent\textbf{(v) $\E$ has a small generating set.} This does not seem to
follow from the previous properties alone. We therefore assume:
\begin{enumerate}[label=(G), leftmargin=*]
  \item There exists a small family $\mathcal{G} = \{G_k\}_{k \in K}$ of free
    coalgebras such that, for every $A \in \Free(\A)$, the coalgebra maps
    $G_k \to A$ are jointly epimorphic in $\A$; that is, the induced map
    \[
      \bigoplus_{k,\ h \colon G_k \to A} \iota(G_k) \longrightarrow \iota(A)
    \]
    is an epimorphism.
\end{enumerate}
Under (G), the family $\mathcal{G}$ generates $\E$. Indeed, let
$f, g \colon A \to B$ in $\E$ be such that $f \circ h = g \circ h$ for every
coalgebra map $h \colon G_k \to A$. Then $\iota(f)$ and $\iota(g)$ agree after
composing with an epimorphism, so $\iota(f) = \iota(g)$, and $f = g$ since
$\iota$ is faithful.

\begin{theorem}\label{thm:Free-topos}
  Suppose $(\A, \otimes, \unit)$ satisfies (1)--(3) and (G). Then
  $\E = \Free(\A)$ is a Grothendieck topos, and the functors
  \[
    \bigl\{\tilde{p}_i^* = \mathord{\Gr} \circ p_i^* \circ \iota \colon \E \to \Set
    \bigr\}_{i \in I}
  \]
  form a jointly conservative family of points.
\end{theorem}

\begin{proof}
  Combine steps (0) and (i)--(v) above with Giraud's theorem.
\end{proof}

In particular, since $\iota$ preserves colimits by (i.a), the special adjoint
functor theorem \cite[Theorem~V.8.2, dual form]{MacLaneCWM} shows that $\iota$
has a right adjoint
\[
  U \colon \A \longrightarrow \E.
\]
It will be useful to recall the description of $U$:
\[
  U(A) \cong \colim_{\iota \downarrow A} G,
\]
where $\iota \downarrow A$ is the comma category whose objects are pairs
$(G, f \colon \iota(G) \to A)$ with $G \in \mathcal{G}$, and an arrow
$(G, f) \to (G', g)$ is a map $u \colon G \to G'$ in $\E$ such that
\[
  \begin{tikzcd}
    \iota(G') \arrow[r, "g"] & A \\
    \iota(G) \arrow[u, "\iota(u)"] \arrow[ur, "f"'] &
  \end{tikzcd}
\]
commutes. The diagram $\iota \downarrow A \to \E$ is given by forgetting the
maps $f$.

\subsection*{The recognition theorem}

We will also need the following hypothesis, which says that the $\{G_k\}$
also ``generate in $\A$'':
\begin{enumerate}[label=(G$'$), leftmargin=*]
  \item For every $A \in \A$, there exists an epimorphism
    $\bigoplus \iota(G_k) \to A$.
\end{enumerate}
It obviously suffices, in view of (G), to have an epimorphism
$\bigoplus \iota(A_i) \to A$ with $A_i \in \E$.

\begin{theorem}\label{thm:krein}
  Suppose $(\A, \otimes, \unit)$ satisfies (1)--(3), (G) and (G$'$). Then
  \[
    U \colon \A \longrightarrow \Ab(\E)
  \]
  is an equivalence of tensor categories, and the diagram
  \[
    \begin{tikzcd}
      \E \arrow[r, "\iota"] \arrow[d, "\Z{[-]}"'] & \A \arrow[dl, "U"] \\
      \Ab(\E) &
    \end{tikzcd}
  \]
  commutes up to natural isomorphism.
\end{theorem}

\begin{proof}
  Theorem~\ref{thm:Free-topos} shows that $\E$ is a topos under (1)--(3)
  and (G). However, we still have to determine whether
  $(\A, \otimes) \simeq (\Ab(\E), \tensor)$.

  If $A \in \A$, then $A$ is an abelian group object. Indeed, define
  \[
    m \colon A \times A = A \oplus A \longrightarrow A
  \]
  simply by $m = \pi_1 + \pi_2$. Similarly, any $f \colon A \to B$ in $\A$ is
  an abelian group homomorphism. Since $U$ is a right adjoint, it preserves
  limits; hence $U(A)$ is an abelian group object in $\E$, and $U$ defines a
  functor
  \[
    U \colon \A \longrightarrow \Ab(\E).
  \]
  The unit gives a map $\eta \colon \id \Rightarrow U \circ \iota$, so for
  every $S \in \E$ there is a map
  \[
    \eta_S \colon S \longrightarrow U \circ \iota(S).
  \]
  However, $U \circ \iota(S)$ is an abelian group object, so this is naturally
  a map $S \to \mathrm{Forget}(U \circ \iota(S))$, from which, by the
  free--forgetful adjunction, we get
  \[
    \tilde{\eta}_S \colon \Z[S] \longrightarrow U \circ \iota(S)
    \quad \text{in } \Ab(\E).
  \]

  The upshot is to show that $U \colon \A \to \Ab(\E)$ is an equivalence.
  First, we study it on ``free'' objects, that is, we determine whether
  $\tilde{\eta}_S \colon \Z[S] \to U \circ \iota(S)$ is a natural isomorphism,
  and then see if we can extend this via colimits.

  Consider, for each $i \in I$, the diagram
  \[
    \begin{tikzcd}
      \E \arrow[d, "\tilde{p}_i^*"'] & \A \arrow[l, "U"'] \arrow[d, "p_i^*"] \\
      \Set & \Ab \arrow[l, "\mathrm{Forget}"]
    \end{tikzcd}
  \]
  If $A = \iota(S)$ for some $S \in \E$, then
  \[
    U(\iota(S)) \cong \colim_{\iota \downarrow \iota(S)} G.
  \]
  Since $\tilde{p}_i^*$ commutes with colimits, we have
  \[
    \tilde{p}_i^* U(\iota(S)) \cong \colim_{\iota \downarrow \iota(S)}
    \tilde{p}_i^*(G),
  \]
  where the diagram $\iota \downarrow \iota(S) \to \Set$ is
  \[
    \begin{tikzcd}[row sep=small]
      \bigl(G, f \colon \iota(G) \to \iota(S)\bigr) \arrow[dd, "u"']
        & & \tilde{p}_i^*(G) \arrow[dd, "\tilde{p}_i^*(u)"] \\
      & \longmapsto & \\
      \bigl(G', g \colon \iota(G') \to \iota(S)\bigr)
        & & \tilde{p}_i^*(G').
    \end{tikzcd}
  \]
  Now, $p_i^* \circ \iota(S) \cong \Z[\tilde{p}_i^*(S)]$. There is a canonical
  map
  \begin{align*}
    \bigl(G, f \colon \iota(G) \to \iota(S)\bigr)
    &\longmapsto
    \Bigl(p_i^* \circ \iota(G) \xrightarrow{p_i^*(f)} p_i^* \circ \iota(S)\Bigr) \\
    &\cong \Bigl(\Z[\tilde{p}_i^*(G)] \to \Z[\tilde{p}_i^*(S)]\Bigr) \\
    &\rightsquigarrow \Bigl(\tilde{p}_i^*(G) \to
      \mathrm{Forget}\bigl(p_i^* \iota(S)\bigr)\Bigr),
  \end{align*}
  which yields a map
  \[
    \chi_i \colon \colim_{\iota \downarrow \iota(S)} \tilde{p}_i^*(G)
    \longrightarrow \mathrm{Forget}\bigl(p_i^* \iota(S)\bigr)
    \cong \mathrm{Forget}\bigl(\Z[\tilde{p}_i^*(S)]\bigr).
  \]

  \begin{claim}
    $\chi_i$ is an isomorphism.
  \end{claim}

  \emph{Surjective.} Given an element $x = r \cdot s \in
  \mathrm{Forget}(\Z[\tilde{p}_i^*(S)])$, with $r \in \Z$ and
  $s \in \tilde{p}_i^*(S)$, by (G) there is a map
  $\bigsqcup_k \tilde{p}_i^*(G_k) \to \tilde{p}_i^*(S)$ that hits $s$ and comes
  from a coalgebra map $h \colon G_k \to S$. Taking $r \cdot \iota(h)$ gives an
  element that hits $r \cdot s$. If $x = \sum_l r_l s_l$, just take the sum of
  the previous maps (on a common source, e.g.\ the product of the $G_k$
  involved, composing with the projections).

  \emph{Injective.} Let $x, y \in \colim \tilde{p}_i^*(G)$ be such that
  $\chi_i(x) = \chi_i(y)$. Then there exist $\alpha, \alpha'$ such that
  $x \in \tilde{p}_i^*(G_{\alpha})$, $y \in \tilde{p}_i^*(G_{\alpha'})$, and
  arrows
  \[
    f_{\alpha} \colon \iota(G_{\alpha}) \to \iota(S),
    \qquad
    f_{\alpha'} \colon \iota(G_{\alpha'}) \to \iota(S),
  \]
  such that, writing
  $\psi \coloneqq f_{\alpha} \circ \iota(\pi_1) - f_{\alpha'} \circ \iota(\pi_2)
  \colon \iota(G_{\alpha} \times G_{\alpha'}) \to \iota(S)$, the induced map
  \[
    \Z[\tilde{p}_i^*(G_{\alpha})] \otimes \Z[\tilde{p}_i^*(G_{\alpha'})]
    \cong \Z[\tilde{p}_i^*(G_{\alpha} \times G_{\alpha'})]
    \xrightarrow{\ p_i^*(\psi)\ } \Z[\tilde{p}_i^*(S)]
  \]
  has an element in the kernel and in $\Gr$, namely $(x, y)$. But the map
  \[
    \Z[\tilde{p}_i^*(G_{\alpha} \times G_{\alpha'})]
    \xrightarrow{\ (p_i^*(\psi) \otimes \id) \circ \Delta\ }
    \Z[\tilde{p}_i^*(S)] \otimes \Z[\tilde{p}_i^*(G_{\alpha} \times G_{\alpha'})]
  \]
  exhibits these elements as a free coalgebra (see (0.c)), which, since
  $\{G_k\}_{k \in K}$ generates $\E$ in the sense of (G), means that there is a
  diagram
  \[
    \begin{tikzcd}[row sep=small]
      & \tilde{p}_i^*(G_{\alpha}) \arrow[dr] & \\
      \tilde{p}_i^*(G_{\alpha''}) \arrow[ur] \arrow[dr] & &
        \mathrm{Forget}\bigl(\Z[\tilde{p}_i^*(S)]\bigr), \\
      & \tilde{p}_i^*(G_{\alpha'}) \arrow[ur] &
    \end{tikzcd}
  \]
  which means $x$ is identified with $y$ in the colimit. This shows that
  $\chi_i$ is injective, and thus an isomorphism.

  Back to the main proof, it is not so hard to see that, for each $S$, the
  composite
  \[
    \tilde{p}_i^* \Z[S] \xrightarrow{\ \tilde{p}_i^* \tilde{\eta}_S\ }
    \tilde{p}_i^* U \circ \iota(S) \xrightarrow{\ \chi_i\ }
    \mathrm{Forget}\bigl(\Z[\tilde{p}_i^* S]\bigr)
  \]
  corresponds to the identity of $\Z[\tilde{p}_i^* S]$, under
  $\tilde{p}_i^* \Z[S] \cong \Z[\tilde{p}_i^* S]$. Since the
  $\{\tilde{p}_i^*\}$ are jointly conservative, this automatically implies that
  the full subcategory inclusion
  \[
    S \longmapsto \Z[S] \in \Ab(\E)
  \]
  is naturally isomorphic to $S \longmapsto U \circ \iota(S)$. In other words,
  the functor
  \[
    \iota(S) \longmapsto U(\iota(S))
  \]
  is fully faithful and essentially surjective on all free sheaves.

  In order to extend this, we want to proceed in a ``Kan extension'' fashion,
  and do so via colimits. But we cannot hope to do so without an extra
  hypothesis, namely that every object $A$ in $\A$ is a quotient of a free one;
  this is (G$'$).

  For every $A$, there is an exact sequence
  \[
    \bigoplus \iota(A_i) \longrightarrow \bigoplus \iota(A_j')
    \longrightarrow A \longrightarrow 0,
  \]
  which becomes
  \[
    \bigoplus \Z[A_i] \longrightarrow \bigoplus \Z[A_j']
    \longrightarrow U(A) \longrightarrow 0,
  \]
  which shows that $U$ is essentially surjective.
  Here we used that $U$ preserves cokernels. To see this, argue pointwise,
  using the argument showing that $\chi_i$ is an isomorphism with a general
  $A$ instead, together with hypothesis (G$'$). Then, any object in $\Ab(\E)$ is
  a cokernel of a map $\Z[S] \to \Z[T]$, which is the image of the cokernel of
  $\iota(S) \to \iota(T)$.
  To see that $U$ is fully faithful, first note that on free objects it is:
  for $S \in \E$ and any $B \in \A$, we have
  \begin{align*}
    \mathrm{Hom}_{\A}\bigl(\iota(S), B\bigr)
    &\cong \mathrm{Hom}_{\E}\bigl(S, U(B)\bigr) \\
    &\cong \mathrm{Hom}_{\Ab(\E)}\bigl(\Z[S], U(B)\bigr)
    \cong \mathrm{Hom}_{\Ab(\E)}\bigl(U\iota(S), U(B)\bigr),
  \end{align*}
  using $\iota \dashv U$ and $\Z[-] \dashv \mathrm{Forget}$, and this composite
  is the map induced by $U$. The same holds for direct sums of free objects.
  For general $A$, choose a presentation $P_1 \to P_0 \to A \to 0$ by such
  sums. Since $\mathrm{Hom}(-, B)$ is left exact and $U$ is exact,
  $\mathrm{Hom}_{\A}(A, B)$ and $\mathrm{Hom}_{\Ab(\E)}(U(A), U(B))$ are the
  kernels of the corresponding maps for $P_0$ and $P_1$, on which $U$ is a
  bijection.

  We have omitted the fact that $U$ preserves direct sums, but this can be
  checked pointwise.

  Also, by construction, the diagram
  \[
    \begin{tikzcd}
      \E & \A \arrow[l, "U"'] \arrow[dl, "U"] \\
      \Ab(\E) \arrow[u, "\mathrm{Forget}"] &
    \end{tikzcd}
  \]
  commutes. Taking (left) adjoints gives the claimed diagram.

  Finally, observe that $U$ intertwines both tensor products: check on
  ``free'' objects and argue by exactness, as in the proof of
  Proposition~\ref{prop:tensor}.
\end{proof}

\begin{remark}\label{rem:krein-converse}
  These conditions are also necessary, in the following sense: if
  $\A = \Ab(\E)$ for a topos $\E$, and the family of fiber functors is induced
  from a jointly conservative family of points of $\E$, then
  $(\A, \otimes, \unit)$ satisfies (1)--(3), (G) and (G$'$).
\end{remark}

%% file: sections/07-example.tex
\section{The case of one fiber functor}
\label{sec:example}

We specialize now to the case with one fiber functor
$p^* \colon \A \to \Ab$. Assume that $\A$ satisfies conditions (1)--(3) and
(G). Then $\E = \Free(\A)$ is a Grothendieck topos, and if $\A$ satisfies
(G$'$), then $\A \simeq \Ab(\E)$.

There is a class of categories $\A$ that satisfy these conditions, namely all
categories of the form $\A = \Mod{\Z[M]}$ (left modules), for a monoid $M$,
with $\E$ the topos of left $M$-sets, i.e.\ functors $\mathbb{B}M \to \Set$,
where $\mathbb{B}M$ (as $\BG$) is the category with one object $*$ and
$\mathrm{Hom}(*, *) = M$.

Recall the following theorem, which is a version of
\cite[Theorem~5.2]{RogersDiscrete} (stated there for presheaves
$[\mathbb{B}M^{\op}, \Set]$, i.e.\ right actions; replace $M$ by $M^{\op}$).

\begin{theorem}[Rogers]\label{thm:rogers}
  A topos $\E$ is equivalent to the topos $[\mathbb{B}M, \Set]$ of left
  $M$-sets, for some monoid $M$, if and only if it admits an essential
  surjective point.
\end{theorem}

Here a point $p$ is \emph{essential} if $p^*$ has a left adjoint $p_!$.

\begin{remark}
  Here we assume that $M$ is \emph{discrete}; indeed, Rogers has since
  expanded his work to topological monoids, see \cite{RogersTopological}.
\end{remark}

The induced point $\tilde{p}^*$ is surjective. To verify that it is
essential:

\begin{theorem}\label{thm:essential}
  The point $\tilde{p}$ is essential if and only if $p^*$ preserves small
  products.
\end{theorem}

\begin{proof}
  Since $\E$ and $\Set$ are Grothendieck topoi, it suffices to show (by the
  adjoint functor theorem) that $\tilde{p}^*$ preserves arbitrary limits. Since
  $\tilde{p}^*$ preserves finite limits (hence equalizers), it is enough that
  $\tilde{p}^*$ preserves small products.

  Given a small family $(S_i)_{i \in I}$ in $\E$, we can write the product
  $\prod_i S_i$ as follows: consider the coordinate-wise comultiplications
  $\Delta_i \colon \Z[S_i] \to \Z[S_i] \tensor \Z[S_i]$ and counits
  $\varepsilon_i \colon \Z[S_i] \to \Z$. These yield maps
  \[
    \prod_i \Z[S_i] \longrightarrow \prod_i \Z[S_i] \tensor \Z[S_i]
    \quad \text{and} \quad
    \prod_i \Z[S_i] \longrightarrow \prod_i \Z.
  \]
  As we did in the construction of $\Gr$, that is, taking equalizers (in
  $\E$, after forgetting) with respect to the canonical comultiplication
  $\Delta_{\can}$ and the canonical counit $\varepsilon_{\can}$, this exhibits
  $\prod_i S_i$ as a finite limit of (possibly infinite) products. But this is
  enough, as $p^*$ preserves these infinite products, which coincide with the
  infinite products in $\E$ after forgetting, and all the other constructions
  go through since both $\Z[-]$ and $\mathrm{Forget}$ commute with $p^*$ and
  $\tilde{p}^*$ in the diagrams specified above.

  Conversely, if $\tilde{p}$ is essential, then $\tilde{p}^*$ preserves all
  limits, so its restriction $p^*$ preserves small products.
\end{proof}

\begin{corollary}\label{cor:monoid}
  If, in addition to (1)--(3), (G) and (G$'$), the fiber functor $p^*$
  preserves small products, then $\A \simeq \Mod{\Z[M]}$ for
  $M = \mathrm{Hom}(\tilde{p}^*, \tilde{p}^*)$, and the diagram
  \[
    \begin{tikzcd}
      \Mod{\Z[M]} \arrow[r, "\mathrm{Forget}"] \arrow[d, "\simeq"'] & \Ab \\
      \A \arrow[ur, "p^*"'] &
    \end{tikzcd}
  \]
  commutes.
\end{corollary}

Consider now a cocommutative bialgebra $R$ over $\Z$. The abelian category
$\Mod{R}$ is equipped with a tensor product and a forgetful map to $\Ab$, which
preserves small products. Furthermore, $\Mod{R}$ already satisfies conditions
(1)--(3), and (G) holds in many examples. However, as soon as it satisfies (G) and (G$'$),
Corollary~\ref{cor:monoid} tells us that in fact $R \cong \Z[M]$ for some
monoid $M$.

\subsection*{The atomic case}

Still assuming the existence of a single conservative fiber functor $p^*$,
suppose that $\A$ satisfies (1)--(3) and, instead of (G), the following
condition:
\begin{enumerate}[label=(At), leftmargin=*]
  \item there exists a small family $\{G_k\}_{k \in K}$ of irreducible free
    coalgebras such that every $A \in \Free(\A)$ is a coproduct of the $G_k$.
\end{enumerate}
Here a free coalgebra is \emph{irreducible} if it is an atom of $\Free(\A)$,
i.e.\ it is not initial and its only subobjects in $\Free(\A)$ are the initial
object and itself. Note that (At) implies (G).

Then it is clear that $\E = \Free(\A)$ is an atomic topos with a surjective
point $\tilde{p}$. It is automatic that $\E$ is connected. By the main theorem
of \cite{DubucLocalic} (Theorem~B there), it follows that
\[
  \E \simeq \mathbb{B}\mathrm{Aut}(\tilde{p}^*)^{\mathrm{loc}},
\]
where $\mathrm{Aut}(\tilde{p}^*)^{\mathrm{loc}}$ is the localic group of
automorphisms of $\tilde{p}^*$, and
$\mathbb{B}\mathrm{Aut}(\tilde{p}^*)^{\mathrm{loc}}$ is the topos of sets with
a continuous action of $\mathrm{Aut}(\tilde{p}^*)^{\mathrm{loc}}$. By this we
mean sets $X$ together with a morphism of localic groups
\[
  \mathrm{Aut}(\tilde{p}^*)^{\mathrm{loc}} \longrightarrow \mathrm{Perm}(X),
\]
where $\mathrm{Perm}(X)$ is the localic group of permutations of $X$. We refer
the reader to \cite{Wraith} for more details on the notion of localic group
and localic action.

If (G$'$) holds, then by Theorem~\ref{thm:krein}
\[
  \A \simeq \Mod{\Z[\mathrm{Aut}(\tilde{p}^*)^{\mathrm{loc}}]},
\]
where we understand the right-hand side as abelian groups with a continuous
linear action of $\mathrm{Aut}(\tilde{p}^*)^{\mathrm{loc}}$.

Finally, assume (1)--(3), (At) and (G$'$), but also that $p^*$ preserves
small products. Then one can replace $\mathrm{Aut}(\tilde{p}^*)^{\mathrm{loc}}$
by the discrete group $\mathrm{Aut}(\tilde{p}^*)$. Indeed, $\tilde{p}$ is then
essential by Theorem~\ref{thm:essential}, and we can apply
\cite[Theorem~3.2.4]{DubucAtomic}. In other words, if $(\A, p^*)$ satisfies
(1)--(3), (G) and (G$'$), and $p^*$ preserves small products, then $\A$
satisfies (At) if and only if $\A \simeq \Mod{\Z[G]}$ for a discrete group $G$.

%% file: sections/99-acknowledgments.tex
\section*{Acknowledgments}

The author wishes to thank Quentin Schroeder. This project arose from
meetings with him to discuss topos theory, which the author remembers fondly.

This work was supported by a grant from Simons Foundation International
[SFI-MPS-T-Institutes-00011977-JS].

\subsection*{AI methodology}

This paper was written with the help of Claude Opus 5.5 (Anthropic) in the
following, perhaps non-standard, way. The manuscript is based on handwritten
notes that the author transmitted as PDFs to the LLM, which then proceeded to
transcribe them into \LaTeX{}, fix typos, point out gaps and errors, suggest
references, and occasionally shorten proofs or propose arguments, some of which
the author adopted (e.g.\ the proof of Proposition~\ref{prop:tensor}). These
contributions were local in nature: the main results, the strategy of their
proofs, and the structure of the paper, as well as the large majority of the
text, are the author's.